\documentclass[11pt]{amsart}
\usepackage[a4paper,margin=25mm]{geometry}
\usepackage{amsmath,amssymb,amsthm,mathtools}
\usepackage{esint}
\usepackage[T1]{fontenc}
\usepackage{lmodern}
\usepackage{microtype}
\usepackage[unicode,hidelinks]{hyperref}
\hypersetup{
 pdftitle={Critical curvature integrability and the Gauss-Bonnet-Chern formula for complete conformal metrics},
 pdfauthor={Leqi Tang},
 pdfsubject={Critical curvature integrability and the Chern boundary term},
 pdfkeywords={complete conformal metrics, scalar curvature, Gauss-Bonnet-Chern formula, Muckenhoupt weights}
}
\numberwithin{equation}{section}
\newtheorem{theorem}{Theorem}[section]
\newtheorem{lemma}[theorem]{Lemma}

\newtheorem{corollary}[theorem]{Corollary}
\theoremstyle{remark}
\newtheorem{example}[theorem]{Example}
\DeclareMathOperator{\Ric}{Ric}
\DeclareMathOperator{\Riem}{Riem}

\newcommand{\R}{\mathbb R}
\newcommand{\E}{\mathcal E}
\newcommand{\dd}{\,d}

\newcommand{\dashint}{\mathpalette\intdash\relax\!\int}
\newcommand{\intdash}[2]{%
  \sbox0{$#1\int$}%
  \rlap{\hbox to \wd0{\hss$#1-$\hss}}}

\title[Critical curvature integrability]
{Critical curvature integrability and the Gauss-Bonnet-Chern formula\\ for complete conformal metrics}
\author{Leqi Tang}
\thanks{Department of Mathematical Sciences, Tsinghua University, Beijing, China. Corresponding author.\newline E-mail address: \texttt{tlq23@mails.tsinghua.edu.cn}.}
\date{}

\begin{document}
\begin{abstract}
Let $M$ be obtained by removing $m$ points from a closed smooth
Riemannian $n$-manifold $(M_0,g_0)$ with $n\geq3$.
For a complete metric $g$ conformal to $g_0$ on $M$, we prove that the full curvature tensor belongs to $L^{n/2}(M,g)$ whenever the scalar curvature belongs to this space. The proof combines estimates for the conformal factor on rescaled annuli with a weighted Calder\'on-Zygmund estimate. If $M_0$ is oriented and $n$ is even, the Euler form $\E(g)$ is absolutely integrable, and the Chern boundary integral tends to one along inverted coordinate spheres on each end. This gives $\int_M\E(g)=\chi(M)-m$.
For each even $n\geq4$, we also construct a complete conformal metric on $\R^n$ for which the scalar curvature belongs to $L^{n/2}$ but the critical $Q$-curvature is not absolutely integrable.
\end{abstract}
\maketitle

\section{Introduction}

Integral curvature bounds connect the geometry of a complete manifold with its topology at infinity.
In dimension two, Huber's theorem \cite{Huber1957} shows that a complete orientable surface with integrable negative part of the Gauss curvature is conformally equivalent to a closed surface with finitely many points removed.
Higher-dimensional analogues under integral curvature bounds were studied by Carron and Herzlich \cite{CarronHerzlich2002} and Chen and Li \cite{ChenLi2022}.

In this paper, we consider complete Riemannian manifolds of dimension $n\geq3$ that admit a smooth conformal compactification by adding finitely many points.
We ask whether $L^{n/2}$ integrability of the scalar curvature implies the same integrability for the full curvature tensor. In even dimensions, we also ask how each end contributes to the Gauss–Bonnet–Chern formula.
The exponent $n/2$ is natural because the corresponding curvature integrals are invariant under constant rescaling of the metric. Since the scalar curvature alone does not determine the full curvature tensor, the main difficulty is to control the remaining curvature components using the conformal structure and completeness.

The integrability of the curvature tensor is determined by its behavior near the punctures. Li and Wang \cite{LiWang2024} proved that complete conformal ends on punctured balls with $R(g)\in L^{n/2}$ have normalized asymptotic volume ratio one and a Euclidean blow-down limit.
In dimension four, they used $Q$-curvature to prove that the full curvature tensor is square integrable and obtained a Gauss-Bonnet-Chern formula.
Our first result extends their integrability conclusion to every dimension $n\geq3$.

\begin{theorem}\label{thm:integrability}
Let $(M_0,g_0)$ be a closed smooth Riemannian manifold of dimension $n\geq3$, and let $p_1,\ldots,p_m$ be distinct points of $M_0$.
Set
\[
 M=M_0\setminus\{p_1,\ldots,p_m\},\quad g=u^{\frac4{n-2}}g_0,
\]
where $u$ is smooth and positive on $M$.
Assume that $(M,g)$ is complete and
\begin{equation}\label{eq:scalar-assumption}
 \int_M|R(g)|^{n/2}\dd V_g<\infty.
\end{equation}
Then
\begin{equation}\label{eq:full-curvature}
 \int_M|\Riem(g)|_g^{n/2}\dd V_g<\infty.
\end{equation}
\end{theorem}

The reverse implication follows by taking traces of the curvature tensor.

We now turn to the second question. Suppose that $n=2k\geq4$ and $M_0$ is oriented. We normalize the Euler form $\E(g)$ by
\[
 \int_{M_0}\E(g_0)=\chi(M_0)
\]
on a closed manifold, where $\chi$ denotes the Euler characteristic \cite{Chern1944,Chern1945}. Since the Euler form is homogeneous of degree $k$ in the curvature components, we have
\begin{equation}\label{eq:euler-bound}
 |\E(g)|\leq C(n)|\Riem(g)|_g^k\dd V_g.
\end{equation}
Theorem \ref{thm:integrability} therefore implies that
$\E(g)$ is absolutely integrable. To compute its integral, it remains to determine the contribution of each end.

\begin{theorem}\label{thm:gbc}
Assume the hypotheses of Theorem \ref{thm:integrability} and suppose that $n=2k\geq4$ and $M_0$ is oriented.
Then $\E(g)$ is absolutely integrable and
\begin{equation}\label{eq:gbc-main}
 \int_M\E(g)=\chi(M)-m=\chi(M_0)-2m.
\end{equation}
More precisely, in inverted normal coordinates at each puncture, let $\Sigma_R$ be the coordinate sphere of radius $R$, with normal directed towards infinity.
If $\mathcal B_g$ denotes the Chern boundary form in the convention
\[
 \chi(K)=\int_K\E(g)+\int_{\partial K}\mathcal B_g
\]
for compact smooth domains $K$, then
\begin{equation}\label{eq:boundary-main}
 \lim_{R\to\infty}\int_{\Sigma_R}\mathcal B_g=1.
\end{equation}
\end{theorem}

In dimension four, we have
\[
 \E(g)=\frac1{32\pi^2}
 \bigl(|\Riem(g)|^2-4|\Ric(g)|^2+R(g)^2\bigr)\dd V_g.
\]
Thus, Theorem \ref{thm:gbc} recovers the formula of Li and Wang \cite[Theorem 1.7]{LiWang2024}.
In related work on total $Q$-curvature, the contributions of the ends are expressed in terms of limiting isoperimetric ratios. Chang, Qing and Yang \cite{ChangQingYang2000} established a Gauss-Bonnet-Chern formula for complete conformal metrics on $\mathbb R^4$ with finite total $Q$-curvature and nonnegative scalar curvature near infinity.
In every even dimension $n\geq4$, Buzano and Nguyen \cite{BuzanoNguyen2019} obtained analogous formulas for conformal metrics on punctured spheres. They considered both complete ends and isolated singularities of finite volume, assuming finite total $Q$-curvature and nonnegative scalar curvature near the punctures.

Under the critical assumption $R(g)\in L^{n/2}$, Wang and Zhou \cite[Corollary 1.2]{WangZhou2026} showed that the normalized isoperimetric ratio tends to one at each complete conformal end.
Using this result, they derived a total $Q$-curvature formula in even dimensions for locally conformally flat manifolds under the additional assumption $Q_g\in L^1$ \cite[Corollary 1.3]{WangZhou2026}. In the case of $m$ complete ends and no other singularities, their formula gives
\[
\frac{1}{\gamma_n}\int_M Q_g\,dV_g=\chi(M)-m,
\]
where $\gamma_n$ is a dimensional constant.

Theorem \ref{thm:gbc} gives the same topological expression for the integral of the Euler form. It applies to any smooth background metric and requires only the scalar curvature assumption \eqref{eq:scalar-assumption}. Moreover, the contribution of each end is determined directly by the limiting Chern boundary integral. As Example \ref{ex:Q-nonintegrability} shows, condition \eqref{eq:scalar-assumption} may hold even when $Q_g\notin L^1(M,g)$.

We now return to the compactification problem.
For a complete conformal metric $g$ on a domain $\Omega\subset M_0$, Chen and Li \cite{ChenLi2022} proved that if
$\operatorname{Ric}(g)\in L^{n/2}(\Omega,g)$, then
$M_0\setminus\Omega$ is finite.
Under assumption $R(g)\in L^{n/2}(\Omega,g)$,
Theorem \ref{thm:integrability} gives the converse.
 Thus, we obtain the following characterization.

\begin{corollary}\label{cor:compactification}
Let $\Omega$ be a domain in a closed connected
Riemannian manifold $(M_0,g_0)$ of dimension $n\geq3$.
Suppose that $g$ is a complete metric on $\Omega$
conformal to $g_0$ and that $R(g)\in L^{n/2}(\Omega,g)$. Then
\[
 M_0\setminus\Omega\mbox{\upshape\ is finite}
 \quad\Longleftrightarrow\quad
 \Ric(g)\in L^{n/2}(\Omega,g)
 \quad\Longleftrightarrow\quad
 \Riem(g)\in L^{n/2}(\Omega,g).
\]
\end{corollary}

We briefly outline the proofs.
In Section 2, we pass to inverted coordinates and write
$g=v^{4/(n-2)}h$. Set $p=n/2$. The key step is to deduce $D^2v/v\in L^p$ from the scalar curvature equation $\Delta_h v=fv$ with $f\in L^p$. To this end, we use the annular estimates of Li and Wang \cite{LiWang2024} to show that $v^{-p}\in A_p$.
For related work on $A_\infty$ weights under critical
scalar curvature bounds, see Aldana, Carron and Tapie
\cite{AldanaCarronTapie2021}.
In Section 3, a weighted Calder\'on-Zygmund estimate gives
the desired Hessian bound, and integration by parts yields
$D\log v\in L^n$. These estimates prove Theorem \ref{thm:integrability}.

In Section 4, we use the same estimates to compute the boundary
contribution of each end by comparing the metric with a flat
metric on an annulus. Section 5 gives a family of ends with logarithmic conformal factors and an example with nonintegrable $Q$-curvature.

\section{Conformal ends and weights}\label{sec:weights}
Let $B_r(x)$ be the Euclidean ball of radius $r$ centered
at $x$, with $B_r=B_r(0)$ and $B=B_1$.
We write $\delta$ for the Euclidean metric on $\R^n$,
$D$ for the Euclidean derivative and
$\Delta=\sum_i\partial_i^2$ for the Laplacian.
The average over the integration domain is denoted by
$\dashint$.

Set $p=n/2$. Let $g_0$ be a smooth metric on $\overline B$ in normal coordinates at the origin.
Suppose that $g=u^{4/(n-2)}g_0$ is smooth on $B\setminus\{0\}$, complete at the puncture and satisfies
\[
 \int_{B\setminus\{0\}}|R(g)|^{n/2}\dd V_g<\infty.
\]
The inversion $x=I(y)=y/|y|^2$ sends the puncture to infinity.
Its differential is $DI_y=|y|^{-2}Q_y$, where $Q_y$ is the
reflection across $y^\perp$.
To remove the factor $|y|^{-4}$ in $I^*g_0$, set
$h=|y|^4 I^*g_0$. Then
\[
 I^*g=v^{\frac{4}{n-2}}h,\quad
 v(y)=|y|^{2-n}u(I(y)).
\]
We continue to write $g$ for $I^*g$.
Since inversion reverses orientation, we use the pullback
orientation when integrating differential forms.

In normal coordinates, $g_0(x)-\delta=O(|x|^2)$,
$Dg_0(x)=O(|x|)$ and $D^2g_0(x)=O(1)$.
Since $Q_y$ is orthogonal,
\[
 h(y)-\delta=Q_y^\top\bigl(g_0(I(y))-\delta\bigr)Q_y.
\]
Set $r=|y|$. For $0\leq j\leq 2$, we have
$D^jI=O(r^{-1-j})$ and $D^jQ_y=O(r^{-j})$.
The chain rule gives $D^j(g_0\circ I-\delta)=O(r^{-2-j})$.
Applying the product rule, we obtain for $r>R_0$
\begin{equation}\label{eq:h-AE}
 |h-\delta|\leq Cr^{-2},\quad
 |Dh|\leq Cr^{-3},\quad
 |D^2h|\leq Cr^{-4}.
\end{equation}

For sufficiently large $R_0$, $h$ and $\delta$ are uniformly
comparable. The bound
$|\Riem(h)|_h\leq C(|D^2h|+|Dh|^2)$ then implies
\begin{equation}\label{eq:h-curvature}
 |\Riem(h)|_h\leq Cr^{-4}.
\end{equation}

Write $\Delta_h=a^{ij}\partial_{ij}+b^i\partial_i$. Since $a^{ij}=h^{ij}$ and $|b^i|\leq C|Dh|$, it follows from \eqref{eq:h-AE} that
\begin{equation}\label{eq:coefficients}
 |a^{ij}-\delta^{ij}|\leq Cr^{-2},\quad |b^i|\leq Cr^{-3}.
\end{equation}
We now write $x$ for the inverted coordinates. The conformal scalar curvature equation is
\begin{equation}\label{eq:scalar-equation}
 \Delta_hv=fv,\quad
 f=\frac{n-2}{4(n-1)}
 \left(R(h)-R(g)v^{\frac4{n-2}}\right).
\end{equation}
By \eqref{eq:h-curvature}, $|R(h)|\leq C|x|^{-4}$, so
\[
 \int_{\R^n\setminus B_{R_0}}|R(h)|^p\dd V_h
 \leq C\int_{R_0}^\infty r^{n-1-4p}\dd r
 = C\int_{R_0}^\infty r^{-n-1}\dd r<\infty.
\]
Since $2p=n$, the volume factor is $v^{4p/(n-2)}$, and hence
\[
 \int_{\R^n\setminus B_{R_0}}
 \left|R(g)v^{\frac4{n-2}}\right|^p\dd V_h
 =\int_{\R^n\setminus B_{R_0}}|R(g)|^p\dd V_g<\infty.
\]
Since $\dd V_h$ and $\dd x$ are comparable, $f\in L^p(\R^n\setminus B_{R_0})$.

Fix a smooth positive extension of $v$ from
$\{|x|\geq 2\}$ to $\R^n$.
The conformal change formula for the Ricci tensor involves
$D^2\log v$, which contains the term $D^2v/v$.
Recall the classical Calder\'on-Zygmund estimate
\[
 \|D^2\psi\|_{L^p(\R^n)}
 \leq C\|\Delta\psi\|_{L^p(\R^n)},
 \quad \psi\in C_c^\infty(\R^n).
\]
This follows from the $L^p$ boundedness of second-order
Riesz transforms for $1<p<\infty$.
In our case, since
\[
 \int_{\R^n}\left|\frac{D^2v}{v}\right|^p\,dx
 =\int_{\R^n}|D^2v|^p v^{-p}\,dx,
\]
we need the corresponding estimate with weight $v^{-p}$.

A locally integrable positive function $w$ belongs to the
Muckenhoupt class $A_p$ if
\[
 [w]_{A_p}:=\sup_{B_r(x)}
 \left(\dashint_{B_r(x)}w\,dx\right)
 \left(\dashint_{B_r(x)}w^{-1/(p-1)}\,dx\right)^{p-1}
 <\infty.
\]
For such weights, the theorem of Coifman and Fefferman
\cite{CoifmanFefferman1974} implies that the second-order
Riesz transforms are bounded on $L^p(w\,dx)$.
Consequently,
\begin{equation}\label{eq:weighted-CZ}
 \int_{\R^n}|D^2\psi|^p w\,dx
 \leq C\int_{\R^n}|\Delta\psi|^p w\,dx,
 \quad \psi\in C_c^\infty(\R^n),
\end{equation}
where $C$ depends only on $n$, $p$ and $[w]_{A_p}$.

To apply \eqref{eq:weighted-CZ} with $w=v^{-p}$,
we need to verify that $v^{-p}\in A_p$.
We first estimate the normalized conformal factor on dyadic annuli. Since a ball may intersect many such annuli, we also need to compare the normalizing constants at adjacent scales.

\begin{lemma}\label{lem:annuli}
For each sufficiently large integer $j$, choose $c_j>0$ so that
\[
 v_j(x)=c_jv(2^jx),\quad \int_{B_2\setminus B}\log v_j\dd x=0.
\]
Then $\log v_j\to0$ strongly in $W^{1,p}(B_4\setminus \overline B_{1/2})$.
For each $s>0$, there is $C(s)<\infty$ such that
\begin{equation}\label{eq:moments}
 \int_{B_2\setminus B}(v_j^s+v_j^{-s})\dd x\leq C(s)
\end{equation}
for all sufficiently large $j$.
Moreover,
\begin{equation}\label{eq:slow-normalization}
 \lim_{j\to\infty}\frac{c_{j+1}}{c_j}=1.
\end{equation}
\end{lemma}

\begin{proof}
Set $A=B_4\setminus\overline B_{1/2}$ and fix an annulus $U$ with $A\subset\subset U\subset\subset\R^n\setminus\{0\}$.
With $h_j(x)=h(2^jx)$ in coordinates and $f_j(x)=2^{2j}f(2^jx)$,
the rescaled equation is $\Delta_{h_j}v_j=f_jv_j$.
In divergence form, the equation becomes
\[
 -\partial_a\bigl(\sqrt{\det h_j}\,h_j^{ab}\partial_bv_j\bigr)
 =-\sqrt{\det h_j}\,f_jv_j.
\]

By \eqref{eq:h-AE}, on $U$ we have $h_j-\delta=O(2^{-2j})$ and
$Dh_j(x)=2^j(Dh)(2^jx)=O(2^{-2j})$.
The coefficient matrices $\sqrt{\det h_j}\,h_j^{ab}$ therefore
converge to the identity in $C^1(U)$. In particular, they are
uniformly elliptic with a uniform $C^1$ bound.

Since $2p=n$, $\|f_j\|_{L^p(U)}^p=\int_{2^jU}|f|^p\dd x\to0$. Since $\sqrt{\det h_j}\to 1$ uniformly on $U$, we also have
$-\sqrt{\det h_j}\,f_j\to 0$ in $L^p(U)$.

Fix $1<q<p$. Cover $\overline A$ by finitely many balls $K$
such that $2K\subset U$.
For sufficiently large $j$, it follows from \cite[Lemma 2.2]{LiWang2024} that
\[
 \|D\log v_j\|_{W^{1,q}(K)}\leq C
\]
for each covering ball $K$, where $C$ is independent of $j$.
Summing over the covering balls, we obtain
\[
 \|D\log v_j\|_{W^{1,q}(A)}\leq C(q).
\]
Since $\log v_j$ has zero mean on $B_2\setminus B$,
Poincar\'e's inequality then yields
\[
 \|\log v_j\|_{W^{2,q}(A)}
 \leq C\|D\log v_j\|_{W^{1,q}(A)}
 \leq C(q).
\]

To prove \eqref{eq:moments}, let $K$ be a ball with $2K\subset A$. By H\"older's inequality and the preceding estimate, we have
\[
 m_{j,K}:=\dashint_K\log v_j\,dx,\quad
 |m_{j,K}|\leq |K|^{-1/q}\|\log v_j\|_{L^q(A)}\leq C_K.
\]
It follows from \cite[Lemma~2.2]{LiWang2024} that, for all sufficiently large $j$,
\[
 e^{-m_{j,K}}\|v_j\|_{W^{2,q}(K)}
 +e^{m_{j,K}}\|v_j^{-1}\|_{W^{2,q}(K)}\leq C_K.
\]
Given $s>0$, choose $1<q<p$ with $nq/(n-2q)>s$.
Since $|m_{j,K}|\leq C_K$, Sobolev embedding and
H\"older's inequality give
\[
 \int_K(v_j^s+v_j^{-s})\,dx
 \leq C_K\bigl(\|v_j\|_{W^{2,q}(K)}^s
 +\|v_j^{-1}\|_{W^{2,q}(K)}^s\bigr)\leq C_K.
\]
Summing over a finite cover of $\overline B_2\setminus B$
by such balls gives \eqref{eq:moments}.

We next show that $\log v_j\to0$ in $W^{1,p}(A)$.
For $\max\{1,n/3\}<q<p$, we have $p<nq/(n-q)$.
Thus the uniform $W^{2,q}(A)$ bound and the compact Sobolev
embedding imply that $\{\log v_j\}$ is precompact in $W^{1,p}(A)$.
Let $\phi$ be any subsequential limit in $W^{1,p}(A)$.
Passing to a subsequence, we may assume that
$\log v_j\to\phi$ in $W^{1,p}(A)$ and almost everywhere on $A$.

To identify $\phi$, we return to the original coordinates
near the puncture. Since $g$ is complete, the end has infinite volume by \cite[Remark 1.3]{LiWang2024}.
Set $r_j=2^{-j}$.
It follows from \cite[Lemma 3.1]{LiWang2024} and the compact
Sobolev embedding that, along a further subsequence,
\[
 a_jr_j^{(n-2)/2}u(r_jz)\to |z|^{2-n}
 \quad\text{a.e. on }I(A)
\]
for some $a_j>0$.
Set $d_j=a_j/(c_jr_j^{(n-2)/2})$. Since
$I(2^jx)=r_jI(x)$,
\[
 d_jv_j(x)
 =|x|^{2-n}a_jr_j^{(n-2)/2}u(r_jI(x))
 \to |x|^{2-n}|I(x)|^{2-n}=1
 \quad\text{a.e. on }A.
\]
Consequently,
\[
 \log d_j=\log(d_jv_j)-\log v_j\to-\phi
 \quad\text{a.e. on }A.
\]
Since $d_j$ is independent of $x$, $\phi$ is constant
almost everywhere.
Moreover, $\phi$ has zero mean on $B_2\setminus B$,
so $\phi=0$.
By precompactness, the full sequence $\log v_j$ converges
to zero in $W^{1,p}(A)$.

Finally, we compare $c_j$ and $c_{j+1}$.
Since
\[
 v_j(2x)=\frac{c_j}{c_{j+1}}v_{j+1}(x)
\]
and $\log v_{j+1}$ has zero mean on $B_2\setminus B$,
we obtain
\[
 \log\frac{c_j}{c_{j+1}}
 =\dashint_{B_2\setminus B}\log v_j(2x)\,dx
 =\dashint_{B_4\setminus B_2}\log v_j\,dx.
\]
The last average tends to zero since $\log v_j\to0$
in $L^p(A)$.
This proves \eqref{eq:slow-normalization}.
\end{proof}

We now verify the $A_p$ condition for $v^{-p}$.
For balls centered at the origin, we will use \eqref{eq:slow-normalization} to sum the annular estimates obtained from \eqref{eq:moments}.

\begin{lemma}\label{lem:weight}
For $p=n/2$, we have $v^{-p}\in A_p(\R^n)$.
\end{lemma}

\begin{proof}
We first consider balls $B_r(x)$ with $r\leq |x|/4$
and $|x|$ sufficiently large.
Choose $c>0$ so that $\dashint_{B_r(x)}\log(cv)\,dz=0$.
For $y\in B_2$, set
\[
 \widetilde v(y)=cv(x+ry),\quad
 \widetilde h(y)=h(x+ry).
\]
It follows from~\eqref{eq:scalar-equation} and the choice of $c$ that
\[
 \Delta_{\widetilde h}\widetilde v
 =r^2f(x+ry)\widetilde v\quad\text{in }B_2,
 \quad
 \dashint_B\log\widetilde v\,dy=0.
\]
Since $|x+ry|\geq |x|/2$ for $y\in B_2$,
the rescaled coefficients are uniformly elliptic
and bounded in $C^1(B_2)$ by \eqref{eq:h-AE}.
Moreover, since $2p=n$,
\[
 \int_{B_2}|r^2f(x+ry)|^p\,dy
 =\int_{B_{2r}(x)}|f(z)|^p\,dz
 \leq\int_{\{|z|\geq |x|/2\}}|f(z)|^p\,dz\to0
\]
as $|x|\to\infty$, uniformly in $r\leq |x|/4$.
We can therefore apply~\cite[Lemma~2.2]{LiWang2024}
to $\widetilde v$ for sufficiently large $|x|$.
For each $s>0$, the same Sobolev embedding argument
as in the proof of~\eqref{eq:moments} yields
\[
 \dashint_{B_r(x)}\bigl((cv)^s+(cv)^{-s}\bigr)\,dz
 =\dashint_B\bigl(\widetilde v^s+\widetilde v^{-s}\bigr)\,dy
 \leq C(s).
\]
Taking $s=p$ and $s=p/(p-1)$, respectively, we obtain
\[
 \dashint_{B_r(x)}v^{-p}\,dz\leq Cc^p,\quad
 \dashint_{B_r(x)}v^{p/(p-1)}\,dz
 \leq Cc^{-p/(p-1)}.
\]
The powers of $c$ cancel in the $A_p$ product. Hence
\begin{equation}\label{eq:weight-ball}
 \left(\dashint_{B_r(x)}v^{-p}\,dz\right)
 \left(\dashint_{B_r(x)}v^{p/(p-1)}\,dz\right)^{p-1}
 \leq C.
\end{equation}

We next consider balls centered at the origin.
To control the two averages in \eqref{eq:weight-ball},
we use the annular estimates from Lemma \ref{lem:annuli}.

Let $s=-p$ or $s=p/(p-1)$.
For all sufficiently large $j$, the change of variables
$x=2^jy$ and \eqref{eq:moments} yield
\[
 \int_{B_{2^{j+1}}\setminus B_{2^j}}v^s\,dx
 =2^{nj}c_j^{-s}\int_{B_2\setminus B}v_j^s\,dy
 \leq C2^{nj}c_j^{-s}.
\]
To sum these estimates, set $b_j=2^{nj}c_j^{-s}$.
It follows from~\eqref{eq:slow-normalization} that
\[
 \frac{b_j}{b_{j+1}}
 =2^{-n}\left(\frac{c_{j+1}}{c_j}\right)^s
 \to 2^{-n}.
\]
Since $2^{-n}<1/2$, we may choose $J$ sufficiently large
so that $b_j\leq b_{j+1}/2$ for all $j\geq J$.
Iterating this inequality, we obtain
\[
 b_j\leq 2^{j-\ell}b_\ell,
 \quad J\leq j\leq\ell.
\]
Since $J$ is fixed and $v$ is smooth and positive,
we may increase $C$ so that
\[
 \int_{B_{2^J}}v^s\,dx\leq Cb_J.
\]
Summing over the dyadic annuli, we conclude that
\begin{equation}\label{eq:dyadic-sum}
 \int_{B_{2^{\ell+1}}}v^s\,dx
 \leq C\sum_{j=J}^{\ell}b_j
 \leq Cb_\ell\sum_{j=J}^{\ell}2^{j-\ell}
 \leq C2^{n\ell}c_\ell^{-s}.
\end{equation}

Dividing both sides of \eqref{eq:dyadic-sum}
by $|B_{2^{\ell+1}}|$, we obtain
\[
 \dashint_{B_{2^{\ell+1}}}v^s\,dx
 \leq Cc_\ell^{-s},
 \quad s=-p,\ \frac{p}{p-1}.
\]
As before, the powers of $c_\ell$ cancel in the $A_p$ product.
Thus \eqref{eq:weight-ball} holds for all sufficiently large
dyadic balls centered at the origin.

For $2^\ell\leq r<2^{\ell+1}$, we have
$B_r\subset B_{2^{\ell+1}}$ and
$|B_{2^{\ell+1}}|\leq 2^n|B_r|$.
Hence the estimate extends to all large balls centered
at the origin.
Finally, if $r>|x|/4$, then $B_r(x)\subset B_{5r}(0)$
and $|B_{5r}(0)|=5^n|B_r(x)|$.
The same comparison proves \eqref{eq:weight-ball}
for $B_r(x)$ when $r$ is large.
The remaining balls lie in a fixed compact set,
where both $v$ and $v^{-1}$ are bounded.
\end{proof}

\section{Critical curvature integrability}\label{sec:curvature}

We first estimate the derivatives of $\log v$ that appear
in the conformal change formula for the Ricci tensor.
By Lemma \ref{lem:weight}, we can now apply the weighted
estimate \eqref{eq:weighted-CZ} with $w=v^{-p}$
to control $D^2v/v$.

\begin{lemma}\label{lem:critical-derivatives}
The smooth positive extension of $v$ satisfies
\[
 \int_{\R^n}\left|\frac{D^2v}{v}\right|^p\dd x<\infty,
 \quad
 \int_{\R^n}|D\log v|^n\dd x<\infty.
\]
Consequently, $D^2\log v\in L^p(\R^n)$.
\end{lemma}

\begin{proof}
For $R>2R_0$, let $\eta_R$ be a smooth cutoff function
such that $0\leq\eta_R\leq1$, $\eta_R=1$ on $B_R$
and $\eta_R=0$ outside $B_{2R}$, with
$|D\eta_R|\leq C/R$ and $|D^2\eta_R|\leq C/R^2$.
Set $\psi_R=\eta_Rv$.
Applying~\eqref{eq:weighted-CZ} with $w=v^{-p}$, we obtain
\[
 \int_{\R^n}\left|\frac{D^2\psi_R}{v}\right|^p\,dx
 \leq C\int_{\R^n}\left|\frac{\Delta\psi_R}{v}\right|^p\,dx.
\]
Since $\psi_R=v$ on $B_R$, it suffices to obtain
a uniform bound for the left-hand side.
On the right-hand side, the integral over $B_{R_0}$
is independent of $R$.

On the end, we write
\[
 \Delta\psi_R
 =\Delta_h(\eta_Rv)+(\Delta-\Delta_h)\psi_R.
\]
Using the product rule, $\Delta_hv=fv$
and \eqref{eq:coefficients}, we obtain
\[
\left|\frac{\Delta\psi_R}{v}\right|
 \leq |f|+CR_0^{-2}\left|\frac{D^2\psi_R}{v}\right|
+C|x|^{-3}|D\log v| +C|D\eta_R||D\log v|+C|D^2\eta_R|.
\]

To control the two terms involving $D\log v$,
we use Lemma~\ref{lem:annuli}.
Since $D\log v_j(y)=2^jD\log v(2^jy)$ and $2p=n$,
we have
\[
 2^{-jp}\int_{B_{2^{j+1}}\setminus B_{2^j}}
 |D\log v|^p\,dx
 =\int_{B_2\setminus B}|D\log v_j|^p\,dy
 \to0.
\]
As $B_{2R}\setminus B_R$ is contained in the union of
two adjacent dyadic annuli, it follows that
\begin{equation}\label{eq:annular-gradient}
 R^{-p}\int_{B_{2R}\setminus B_R}|D\log v|^p\,dx
 \leq C,\quad R\geq R_0.
\end{equation}
In particular,
\[
 \int_{B_{2R}\setminus B_R}|x|^{-3p}|D\log v|^p\,dx
 \leq CR^{-2p}.
\]
Summing over dyadic annuli, we conclude that
$|x|^{-3}D\log v\in L^p$ on the end.

For the cutoff terms, \eqref{eq:annular-gradient}
and $2p=n$ yield
\[
\int_{\R^n}\bigl(|D\eta_R|^p|D\log v|^p
 +|D^2\eta_R|^p\bigr)\,dx\leq CR^{-p}\int_{B_{2R}\setminus B_R}
 |D\log v|^p\,dx+CR^{n-2p}\leq C.
\]

Using these bounds and the fact that $f\in L^p$ on the end,
we deduce from \eqref{eq:weighted-CZ} that
\[
 \int_{\R^n}\left|\frac{D^2\psi_R}{v}\right|^p\,dx
 \leq C(R_0)+CR_0^{-2p}
 \int_{\R^n}\left|\frac{D^2\psi_R}{v}\right|^p\,dx,
\]
where $C$ is independent of $R$ and $R_0$.
Choose $R_0$ so that $CR_0^{-2p}<1/2$.
Absorbing the last term and using $\psi_R=v$ on $B_R$,
we obtain $\int_{B_R}|D^2v/v|^p\dd x\leq 2C(R_0)$.
Letting $R\to\infty$, we conclude that
$D^2v/v\in L^p(\R^n)$.

We now use this bound to show that $D\log v\in L^n(\R^n)$.
Since $D(v^{1-n})=-(n-1)v^{-n}Dv$, integration by parts yields
\[
 (n-1)\int\eta_R^n|D\log v|^n\,dx
 =\int v^{1-n}\operatorname{div}
 \bigl(\eta_R^n|Dv|^{n-2}Dv\bigr)\,dx.
\]
Using $|\operatorname{div}(|Dv|^{n-2}Dv)|
\leq C|Dv|^{n-2}|D^2v|$, we obtain
\[
\begin{aligned}
 (n-1)\int\eta_R^n|D\log v|^n\,dx
 &\leq C\int\left|\frac{D^2v}{v}\right|
 (\eta_R|D\log v|)^{n-2}\,dx\\
 &\quad+n\int|D\eta_R|
 (\eta_R|D\log v|)^{n-1}\,dx.
\end{aligned}
\]
By Young's inequality,
\[
 \int_{B_R}|D\log v|^n\,dx
 \leq C\int_{\R^n}\left(
 \left|\frac{D^2v}{v}\right|^p+|D\eta_R|^n
 \right)\,dx\leq C,
\]
where the last bound follows from $D^2v/v\in L^p$
and $\int|D\eta_R|^n\,dx\leq C$.
Letting $R\to\infty$, we obtain $D\log v\in L^n(\R^n)$.
Finally, $D^2\log v\in L^p(\R^n)$ follows from
\[
 |D^2\log v|
 \leq \left|\frac{D^2v}{v}\right|+|D\log v|^2
\]
and $2p=n$.
\end{proof}

\begin{proof}[Proof of Theorem \ref{thm:integrability}]
We first show that $\Ric(g)\in L^p(M,g)$.
On each end, write $g=e^{2\varphi}h$ with
$\varphi=2\log v/(n-2)$.
Lemma~\ref{lem:critical-derivatives} implies that
$D\varphi\in L^n$ and $D^2\varphi\in L^p$.

To estimate the Hessian with respect to $h$, recall
from \eqref{eq:h-AE} that
$|\Gamma(h)|\leq C|x|^{-3}$, so $\Gamma(h)\in L^n$
on the end.
Since $h$ is uniformly comparable to $\delta$, we have
\[
 |\nabla_h^2\varphi|_h
 \leq C\bigl(|D^2\varphi|+|\Gamma(h)||D\varphi|\bigr).
\]
H\"older's inequality and $2p=n$ then imply that
$\nabla_h^2\varphi\in L^p(h)$ and
$\nabla_h\varphi\in L^n(h)$.

The Ricci transformation formula implies
\[
 |\Ric(g)|_h\leq |\Ric(h)|_h+
 C\bigl(|\nabla_h^2\varphi|_h+|\nabla_h\varphi|_h^2\bigr).
\]
By \eqref{eq:h-curvature}, $|\Ric(h)|_h\leq C|x|^{-4}$,
so all terms on the right are in $L^p(h)$ on the end.
At the critical exponent, the conformal factors cancel in the identity
\[
 |\Ric(g)|_g^p\dd V_g
 =e^{(n-2p)\varphi}|\Ric(g)|_h^p\dd V_h
 =|\Ric(g)|_h^p\dd V_h.
\]
The ends are finite in number and their complement is compact.
Hence $\Ric(g)\in L^p(M,g)$.

For $n\geq4$, conformal invariance and the smoothness of $g_0$ on $M_0$ give
\[
 \int_M|W(g)|_g^p\dd V_g
 =\int_M|W(g_0)|_{g_0}^p\dd V_{g_0}<\infty.
\]
In dimension three, $W(g)=0$. In either case,
$|\Riem(g)|_g\leq C(n)(|W(g)|_g+|\Ric(g)|_g)$
by the curvature decomposition. This proves \eqref{eq:full-curvature}.
\end{proof}

\begin{proof}[Proof of Corollary \ref{cor:compactification}]
Suppose that $M_0\setminus\Omega$ is finite.
By Theorem \ref{thm:integrability}, $\Riem(g)\in L^{n/2}(\Omega,g)$. Taking a trace, we obtain $\Ric(g)\in L^{n/2}(\Omega,g)$. Conversely, if $\Ric(g)\in L^{n/2}(\Omega,g)$,
then $M_0\setminus\Omega$ is finite by \cite[Theorem 1.4]{ChenLi2022}.
\end{proof}

\section{The Chern boundary term}\label{sec:boundary}

We now use the estimates from Section \ref{sec:curvature}
to determine the contribution of each end.

Recall that for a compact oriented domain $K$ of even
dimension with smooth boundary, the Gauss-Bonnet-Chern
formula takes the form
\begin{equation}\label{eq:gbc-boundary}
 \chi(K)=\int_K\E(g)+\int_{\partial K}\mathcal B_g,
\end{equation}
where the boundary form is defined with respect to
the outward unit normal \cite{Chern1944,Chern1945}.

\begin{proof}[Proof of Theorem~\ref{thm:gbc}]
By Theorem \ref{thm:integrability} and \eqref{eq:euler-bound},
$\E(g)$ is absolutely integrable.
We next show that the boundary integral tends to one
on each end.

Fix an end and write $g=e^{2\varphi}h$ with
$\varphi=2\log v/(n-2)$.
To compare the boundary integral on $\Sigma_R$ with
that of a Euclidean sphere, we modify the metric
on an annulus.

For large $R$, let $A_R=\{R\leq |x|\leq 2R\}$ and
$c_R=\dashint_{A_R}\varphi\dd x$.
Choose a smooth radial cutoff function $\eta_R$ on $A_R$
such that $0\leq\eta_R\leq1$, $\eta_R=1$ near $\Sigma_R$
and $\eta_R=0$ near $\Sigma_{2R}$, with
$|D^j\eta_R|\leq CR^{-j}$ for $j=1,2$.
Define
\[
 \varphi_R=c_R+\eta_R(\varphi-c_R),\quad
 h_R=\delta+\eta_R(h-\delta),\quad
 g_R=e^{2\varphi_R}h_R.
\]
Then $g_R=g$ near $\Sigma_R$ and
$g_R=e^{2c_R}\delta$ near $\Sigma_{2R}$.

Let $\nu_A$ be the outward unit normal of $(A_R,g_R)$, and let
$\nu$ be the $g$-unit normal to $\Sigma_R$ pointing towards infinity.
Set $\bar g=e^{2c_R}\delta$ on $\overline B_{2R}$.
Since $g_R=\bar g$ near $\Sigma_{2R}$ and the outward normals agree,
\[
 \int_{\Sigma_{2R}}\mathcal B_{g_R}(\nu_A)
 =\int_{\partial B_{2R}}\mathcal B_{\bar g}
 =\chi(\overline B_{2R})-\int_{\overline B_{2R}}\E(\bar g)
 =1.
\]
Near $\Sigma_R$, we have $g_R=g$, and $\nu_A=-\nu$ on $\Sigma_R$.
Since the boundary density is odd in the second fundamental form,
\[
 \int_{\Sigma_R}\mathcal B_{g_R}(\nu_A)
 =\int_{\Sigma_R}\mathcal B_g(-\nu)
 =-\int_{\Sigma_R}\mathcal B_g(\nu).
\]
The annulus $A_R$ retracts onto the odd-dimensional sphere $\Sigma_R$.
Thus \eqref{eq:gbc-boundary} gives
\[
 0=\chi(A_R)
 =\int_{A_R}\E(g_R)+1-\int_{\Sigma_R}\mathcal B_g(\nu).
\]

To estimate $\int_{A_R}\E(g_R)$, we first control
the derivatives of $\varphi_R$.
All $L^q$ norms below are taken on $A_R$ with respect to $\dd x$.
By Poincar\'e's and H\"older's inequalities,
\[
\|D\varphi_R\|_{L^n}
 \leq C\|D\varphi\|_{L^n},
\]
\[
 \|D^2\varphi_R\|_{L^p}\leq C\bigl(\|D^2\varphi\|_{L^p}+R^{-1}\|D\varphi\|_{L^p}\bigr)\leq C\bigl(\|D^2\varphi\|_{L^p}+\|D\varphi\|_{L^n}\bigr),
\]
Both right-hand sides tend to zero by Lemma \ref{lem:critical-derivatives}.

By \eqref{eq:h-AE} and the cutoff bounds, $h_R$ is uniformly comparable
to $\delta$, and
\[
 |\Riem(h_R)|_{h_R}\leq CR^{-4},
 \quad |\Gamma(h_R)|\leq CR^{-3}.
\]
The conformal change formula for the curvature tensor
and Young's inequality applied to $R^{-3}|D\varphi_R|$
yield
\[
 e^{2\varphi_R}|\Riem(g_R)|_{g_R}
 \leq C\bigl(R^{-4}+|D^2\varphi_R|+|D\varphi_R|^2\bigr).
\]
Using \eqref{eq:euler-bound} and $2p=n$, we obtain
\begin{align*}
 \left|\int_{\Sigma_R}\mathcal B_g(\nu)-1\right|
 =\left|\int_{A_R}\E(g_R)\right|&\leq C\int_{A_R}
 \bigl(e^{2\varphi_R}|\Riem(g_R)|_{g_R}\bigr)^p
 \dd V_{h_R}\\
 &\leq C\bigl(R^{-n}+\|D^2\varphi_R\|_{L^p}^p
 +\|D\varphi_R\|_{L^n}^n\bigr)
 \to0.
\end{align*}
This proves \eqref{eq:boundary-main} on each end.

Let $K_R$ be the compact domain obtained by cutting off
each end of $M$ at radius $R$.
Its boundary consists of the spheres $\Sigma_{i,R}$,
$1\leq i\leq m$.
Since $K_R$ and $M$ have the same homotopy type,
$\chi(K_R)=\chi(M)$.
By \eqref{eq:gbc-boundary} and \eqref{eq:boundary-main},
\[
 \chi(M)=\lim_{R\to\infty}
 \left(\int_{K_R}\E(g)+\sum_{i=1}^m\int_{\Sigma_{i,R}}\mathcal B_g\right)
 =\int_M\E(g)+m.
\]
Attaching a ball to each boundary sphere of $K_R$ gives $M_0$.
By additivity of the Euler characteristic,
\[
 \chi(M_0)
 =\chi(K_R)+m\bigl(\chi(B^{2k})-\chi(S^{2k-1})\bigr)
 =\chi(M)+m.
\]
This proves \eqref{eq:gbc-main}.
\end{proof}

\section{Examples}\label{sec:example}
The following example shows that under the hypotheses
of Theorem \ref{thm:integrability}, the conformal factor
on an end may tend to zero or infinity.
In dimension four, this is the family of Li and Wang
\cite[Example 6.2]{LiWang2024} in inverted coordinates.

\begin{example}[An end with a logarithmic conformal factor]
Let $n\geq3$ and $a\in\R$. For $r=|x|>e$, set
\[
 v(x)=(\log r)^a,\quad g=v^{\frac4{n-2}}\delta.
\]
Then $v\to0$ for $a<0$ and $v\to\infty$ for $a>0$.
This metric extends to a complete conformal metric on $\R^n$
with $R(g)\in L^{n/2}$. In even dimensions, its Chern boundary
integral on $\partial B_r$ tends to one as $r\to\infty$.
\end{example}

\begin{proof}
A smooth positive extension of $v$ to $\R^n$ gives a complete metric
because the radial length to infinity is
\[
 \int_e^\infty(\log r)^{2a/(n-2)}\dd r=\infty.
\]
For this radial factor, $\Delta v/v=O((r^2\log r)^{-1})$.
The scalar curvature formula therefore gives
\[
 \int_{\{r>e\}}|R(g)|^{n/2}\dd V_g
 \leq C\int_e^\infty\frac{\dd r}{r(\log r)^{n/2}}<\infty.
\]
Under stereographic projection, $g$ is conformal to the round metric on a punctured sphere. As $r\to\infty$, the spheres $\partial B_r$ correspond to round geodesic spheres shrinking to the puncture.
In the inverted normal coordinates, these are coordinate spheres $\Sigma_R$ with $R\to\infty$. In even dimensions, the boundary limit therefore follows from Theorem~\ref{thm:gbc}.
\end{proof}

\begin{example}[Nonintegrable $Q$-curvature]\label{ex:Q-nonintegrability}
For every even $n=2k\geq4$, there is a complete smooth metric $g$ on $\R^n$ conformal to $\delta$ such that
\[
 \int_{\R^n}|R(g)|^k\dd V_g<\infty,
 \quad
 \int_{\R^n}|Q_g|\dd V_g=\infty.
\]
Its Euler form is absolutely integrable and has integral zero.
\end{example}

\begin{proof}
Li and Wang~\cite[Example~6.3]{LiWang2024} gave a radial example in dimension four. Here we take a nonzero real-valued
$\eta\in C_c^\infty(B_1)$ and set
\[
 \varphi(x)=\sum_{j=1}^\infty j^{-1}\eta(x-3je_1),
 \quad g=e^{2\varphi}\delta,
\]
where $e_1=(1,0,\ldots,0)$. The terms have disjoint supports and the sum is locally finite, so $\varphi$ is smooth and bounded. Thus $g$ is uniformly comparable to $\delta$ and is complete.

By the scalar curvature formula and the disjoint supports,
\[
\int_{\R^n}|R(g)|^k\dd V_g\leq C\int_{\R^n}\bigl(|\Delta\varphi|^k+|D\varphi|^{2k}\bigr)\dd x\leq C\sum_{j=1}^\infty(j^{-k}+j^{-2k})<\infty.
\]
By the flat $Q$-curvature formula in \cite[Section 3]{WangZhou2026}
and the disjoint supports,
\[
 \int_{\R^n}|Q_g|\dd V_g=\tfrac12\int_{\R^n}|(-\Delta)^k\varphi|\dd x=\tfrac12\|(-\Delta)^k\eta\|_{L^1(\R^n)}
   \sum_{j=1}^\infty j^{-1}=\infty.
\]
The norm is positive. Indeed, if $(-\Delta)^k\eta=0$, then
$|\xi|^{2k}\widehat\eta(\xi)=0$, so $\widehat\eta=0$ by continuity,
contrary to $\eta\neq0$.

Under stereographic projection, $g$ is conformal to the round metric
on a sphere with one point removed. Since $g$ is complete and
$R(g)\in L^k$, Theorem~\ref{thm:gbc} gives absolute integrability of
$\E(g)$ and
\[
 \int_{\R^n}\E(g)=\chi(\R^n)-1=0.
\]
\end{proof}

\section*{Acknowledgements}
The author is grateful to her supervisor, Professor
Yuxiang Li, for his guidance in choosing the topic
of this paper.

\section*{Statements and Declarations}

\subsection*{Funding}
This research received no specific funding.

\subsection*{Competing interests}
The author declares no competing interests.

\subsection*{Author contributions}
Leqi Tang conducted the research and wrote the manuscript.

\subsection*{Data availability}
No datasets were generated or analysed in this study.

\subsection*{Use of AI}
The author used ChatGPT for mathematical discussions and language editing.
The author takes full responsibility for the final manuscript.

\nocite{*}
\bibliographystyle{plain}
\bibliography{LT}

@article{AldanaCarronTapie2021,
  author  = {Aldana, C. L. and Carron, G. and Tapie, S.},
  title   = {{$A_\infty$}-weights and compactness of conformal metrics under {$L^{n/2}$} curvature bounds},
  journal = {Anal. PDE},
  volume  = {14},
  number  = {7},
  pages   = {2163-2205},
  year    = {2021},
  doi     = {10.2140/apde.2021.14.2163}
}

@article{BuzanoNguyen2019,
  author  = {Buzano, R. and Nguyen, H. T.},
  title   = {The higher-dimensional {Chern-Gauss-Bonnet} formula for singular conformally flat manifolds},
  journal = {J. Geom. Anal.},
  volume  = {29},
  number  = {2},
  pages   = {1043-1074},
  year    = {2019},
  doi     = {10.1007/s12220-018-0029-z}
}

@article{CarronHerzlich2002,
  author  = {Carron, G. and Herzlich, M.},
  title   = {The {Huber} theorem for non-compact conformally flat manifolds},
  journal = {Comment. Math. Helv.},
  volume  = {77},
  number  = {1},
  pages   = {192-220},
  year    = {2002},
  doi     = {10.1007/S00014-002-8336-0}
}

@article{ChangQingYang2000,
  author  = {Chang, S.-Y. A. and Qing, J. and Yang, P. C.},
  title   = {On the {Chern-Gauss-Bonnet} integral for conformal metrics on {$\mathbb{R}^4$}},
  journal = {Duke Math. J.},
  volume  = {103},
  number  = {3},
  pages   = {523-544},
  year    = {2000},
  doi     = {10.1215/S0012-7094-00-10335-3}
}

@article{ChenLi2022,
  author  = {Chen, B. and Li, Y.},
  title   = {{Huber's} theorem for manifolds with {$L^{n/2}$} integrable {Ricci} curvatures},
  journal = {Trans. Amer. Math. Soc.},
  volume  = {375},
  number  = {8},
  pages   = {5907-5922},
  year    = {2022},
  doi     = {10.1090/tran/8703}
}

@article{Chern1944,
  author  = {Chern, S.-S.},
  title   = {A simple intrinsic proof of the {Gauss--Bonnet} formula for closed {Riemannian} manifolds},
  journal = {Ann. of Math. (2)},
  volume  = {45},
  number  = {4},
  pages   = {747-752},
  year    = {1944},
  doi     = {10.2307/1969302}
}

@article{Chern1945,
  author  = {Chern, S.-S.},
  title   = {On the curvatura integra in a {Riemannian} manifold},
  journal = {Ann. of Math. (2)},
  volume  = {46},
  number  = {4},
  pages   = {674-684},
  year    = {1945},
  doi     = {10.2307/1969203}
}

@article{CoifmanFefferman1974,
  author  = {Coifman, R. R. and Fefferman, C.},
  title   = {Weighted norm inequalities for maximal functions and singular integrals},
  journal = {Studia Math.},
  volume  = {51},
  number  = {3},
  pages   = {241-250},
  year    = {1974},
  doi     = {10.4064/sm-51-3-241-250}
}

@article{Huber1957,
  author  = {Huber, A.},
  title   = {On subharmonic functions and differential geometry in the large},
  journal = {Comment. Math. Helv.},
  volume  = {32},
  pages   = {13-72},
  year    = {1957},
  doi     = {10.1007/BF02564570}
}

@article{LiWang2024,
  author  = {Li, Y. and Wang, Z.},
  title   = {Manifolds for which {Huber's} theorem holds},
  journal = {Calc. Var. Partial Differential Equations},
  volume  = {63},
  year    = {2024},
  doi     = {10.1007/s00526-024-02686-9},
  note    = {Article 86},
}

@article{WangZhou2026,
  author  = {Wang, Z. and Zhou, J.},
  title   = {{Three Circles Theorem for Volume of Conformal Metrics}},
  journal = {Commun. Math. Stat.},
  volume  = {14},
  number  = {4},
  pages   = {659-682},
  year    = {2026},
  doi     = {10.1007/s40304-024-00394-6}
}
\end{document}